\documentclass[sn-mathphys,Numbered]{sn-jnl}% Math and Physical Sciences Reference Style
\usepackage{graphicx}%
\usepackage{multirow}%
\usepackage{amsmath,amssymb,amsfonts}%
\usepackage{amsthm}%
\usepackage{mathrsfs}%
\usepackage[title]{appendix}%
\usepackage{xcolor}%
\usepackage{textcomp}%
\usepackage{manyfoot}%
\usepackage{booktabs}%
\usepackage{algorithm}%
\usepackage{algorithmicx}%
\usepackage{algpseudocode}%
\usepackage{listings}%
\usepackage{placeins}
\numberwithin{equation}{section}
\theoremstyle{thmstyleone}%
\newtheorem{theorem}{Theorem}%  meant for continuous numbers
\theoremstyle{thmstyletwo}%
\newtheorem{remark}{Remark}%
\newtheorem{lemma}[theorem]{Lemma}%
\newtheorem{corollary}[theorem]{Corollary}

\theoremstyle{thmstylethree}%

\begin{document}

\title[Maximum principle]{Maximum principle for discrete-time mean-field control problems driven by fractional noises}

\author[1]{\fnm{Yuecai} \sur{Han}}\email{hanyc@jlu.edu.cn}

\author*[1]{\fnm{Yuhang} \sur{Li}}\email{yuhangl22@mails.jlu.edu.cn}

\equalcont{These authors contributed equally to this work.}

\affil[1]{\orgdiv{School of Mathematics}, \orgname{Jilin University}, \orgaddress{ \city{Changchun}, \postcode{130012},  \state{Jilin Province}, \country{China}}}



\abstract{This paper study a discrete-time mean-field stochastic control problem driven by fractional noise with Hurst parameter $H\in(0,1)$, where the coefficients depend on the joint law of the state and control. We  establish existence and uniqueness for a class of mean-field backward stochastic difference equations whose generators incorporate both distributional dependence and conditional history terms arising from fractional noise memory. Based on this well-posedness result, we derive a stochastic maximum principle for the discrete-time mean-field stochastic control problem driven by fractional noise. As applications, a mean-field linear-quadratic problem and a regional air-pollution control model are investigated.}

\keywords{Stochastic maximum principle; Mean-field stochastic optimal control; Fractional noise; Backward stochastic difference equations}

\maketitle

\section{Introduction}

The stochastic maximum principle (SMP) characterizes optimal controls through an adjoint equation and a variational condition, complementing the dynamic programming approach. Its early development includes the works of Kushner \cite{Kushner1972} and Bismut \cite{Bismut1978}. Peng \cite{Peng1990} established a general SMP for controlled stochastic differential equations, allowing nonconvex control domains and control-dependent diffusion coefficients. The adjoint equation is a backward stochastic differential equation (BSDE), whose existence and uniqueness theory was developed by Pardoux and Peng \cite{PardouxPeng1990}. For a systematic treatment of stochastic control and forward-backward systems, see Yong and Zhou \cite{YongZhou1999}.

Random disturbances in many applications exhibit temporal dependence. Fractional Brownian motion (fBm) is a standard model for such effects in continuous time. When $H>1/2$, its increments are positively correlated and display long-range dependence. So the current noise increment is not independent of past information. Maximum principles for systems driven by fBm were studied by Biagini et al. \cite{BiaginiHuOksendalSulem2002} and Han, Hu, and Song \cite{HanHuSong2013}. Further developments include linear-quadratic (LQ) control \cite{HanSun2019}, delayed systems \cite{WangChenHuang2016}, and partially observed systems \cite{ZhengHu2024}.

In discrete-time setting, stochastic control problems are formulated through stochastic difference equations, and their adjoint equations are backward stochastic difference equations (BS$\Delta$Es). Lin and Zhang \cite{LinZhang2015} established a SMP for systems with multiplicative noise. Subsequent extensions cover stochastic games, mean-field and delayed systems, and forward-backward systems; see \cite{WuZhang2022,dong2022maximum,DongNieWu2023,JiZhang2024}.
For discrete-time systems driven by fractional noises. Han and Li \cite{hanli2025,HanLi2026sicon} established the SMP by introducing BS$\Delta$Es driven by both fractional noise and the ``underlying" white noise.

Mean-field stochastic control concerns systems whose dynamics or costs depend on the distributions of the state and control. The stochastic maximum principle for mean-field systems was established by Buckdahn, Djehiche, and Li \cite{BuckdahnDjehicheLi2011}. Controlled McKean--Vlasov dynamics were further investigated by Carmona and Delarue \cite{CarmonaDelarue2015}. In discrete time, existing results include LQ models \cite{ElliottLiNi2013} and maximum principles based on BS$\Delta$Es \cite{dong2022maximum}. We consider the extended mean-field setting, where the coefficients depend on the joint law of the state-control pair rather than on the state law alone, as studied by Acciaio, Backhoff-Veraguas, and Carmona \cite{AcciaioBackhoffCarmona2019}. This dependence involves Lions derivatives with respect to both the state and control variables. Mean-field control systems driven by fractional noise have also been studied in continuous time \cite{BuckdahnJing2017,Sun2023}.

Combining joint-law dependence with fractional-noise memory creates two difficulties. Variations of the coefficients involve both Lions derivative components and hence add expectation terms to the adjoint equation and variational condition. Moreover, the dependence of the current noise increment on the past changes the diffusion contribution from the white-noise case. The innovation representation in \cite{hanli2025} expresses its conditional expectation through the noise history. A rigorous SMP derivation also requires well-posedness of the associated mean-field BS$\Delta$E.

In this paper, we establish a SMP for a discrete-time mean-field control problem driven by fractional noise, whose coefficients depending on the joint law of the state and control. Using the framework of \cite{hanli2025}, we first prove existence and uniqueness for an auxiliary class of mean-field BS$\Delta$Es with law-dependent and conditional-history terms. We  derive the variational equation and prove the convergence of it. We then obtain the adjoint equation and variational inequality. The resulting SMP accounts for both Lions derivative components and fractional-noise memory. We apply it to a mean-field LQ problem, which yields an explicit optimal control, and to a regional air-pollution model, which illustrates the effect of noise history on optimal abatement.

The paper is organized as follows. Section 2 presents the fractional-noise representation, backward stochastic difference decomposition, mean-field notation, and Lions derivatives. Section 3 establishes well-posedness of the auxiliary mean-field BS$\Delta$Es. Section 4 derives the SMP. Sections 5 and 6 give the LQ and regional air-pollution applications, respectively.

\section{Preliminaries}

Throughout, $N$ is a positive integer and $(\Omega,\mathcal F,\mathbb P)$ is a complete probability space. We write $\mathbb E$ for expectation with respect to $\mathbb P$.

\subsection{Fractional noise and backward difference decompositions}

Let $\{\eta_n\}_{n\geq0}$ be independent standard Gaussian random variables, independent of $\mathcal F_0$. Define
\[
\mathcal F_n=\mathcal F_0\vee\sigma(\eta_0,\ldots,\eta_{n-1}),\qquad n\geq1,
\]
Set $\mathbb F=\{\mathcal F_n\}_{n\geq0}$ and $\mathbb E^{\mathcal F_n}[\cdot]=\mathbb E[\cdot\mid\mathcal F_n]$. Then $\eta_n$ is independent of $\mathcal F_n$, with mean zero and variance one.

Let $\{\xi_n^H\}_{n\geq0}$ be a fractional Gaussian noise sequence with Hurst parameter $H\in(0,1)$. We use the innovation representation established in \cite{hanli2025}:
\[
\xi_n^H=\sum_{k=0}^{n}\beta(n,k)\eta_k,
\qquad
\eta_n=\sum_{k=0}^{n}\alpha(n,k)\xi_k^H,
\]
where $\alpha(n,k)$ and $\beta(n,k)$ are inverse deterministic lower-triangular arrays. Define
\begin{equation}\label{gamma-definition}
\gamma(n,k)=\sum_{l=0}^{n-1}\beta(n,l)\alpha(l,k),\qquad 0\leq k<n.
\end{equation}
Conditioning on $\mathcal F_n$ gives
\[
\bar\xi_n^H:=\mathbb E^{\mathcal F_n}[\xi_n^H]
=\sum_{k=0}^{n-1}\gamma(n,k)\xi_k^H.
\]
Moreover, for every $M_n\in L^2(\mathcal F_n)$,
\[
\mathbb E[M_n\xi_n^H]=\mathbb E[M_n\bar\xi_n^H].
\]
This identity makes the contribution of the past noise explicit in the SMP. Further properties of the representation are given in \cite{hanli2025}.

For each $M_{n+1}\in L^2(\mathcal F_{n+1})$, the conditional Galtchouk--Kunita--Watanabe decomposition gives a unique triple $(y_n,z_n,L_{n+1})$, where $y_n,z_n\in L^2(\mathcal F_n)$ and $L_{n+1}\in L^2(\mathcal F_{n+1})$, such that
\[
M_{n+1}=y_n+z_n\eta_n+L_{n+1},\qquad
 y_n=\mathbb E^{\mathcal F_n}[M_{n+1}],\quad
 z_n=\mathbb E^{\mathcal F_n}[M_{n+1}\eta_n],
\]
The remainder $L$ satisfies $\mathbb E^{\mathcal F_n}[L_{n+1}]=\mathbb E^{\mathcal F_n}[L_{n+1}\eta_n]=0$.

For $p\geq1$, let $L^p(\mathcal F_n;\mathbb R^d)$ be the space of $\mathcal F_n$-measurable, $\mathbb R^d$-valued random variables with finite $p$th moments. For $\delta\in(0,1)$ and $p\delta^N\geq1$, define the forward variable-exponent space
\[
\begin{aligned}
L_{\mathcal F}^{p,\delta}(0,N)=\bigg\{X=(X_n)_{n=0}^N:\;X_n\text{ is }\mathcal F_n\text{-measurable such that} \,\mathbb E\sum_{n=0}^N|X_n|^{p\delta^n}<\infty\bigg\}.
\end{aligned}
\]
For backward systems with terminal values $Y_N,Z_N$ and remainders $L_{n+1}$, set
\[
\begin{aligned}
\widehat L_{\mathcal F}^{p,\delta}(0,N)=\bigg\{(Y,Z,L):\;\mathbb E[|Y_N|^p+|Z_N|^p]+&\sum_{n=0}^{N-1}\mathbb E\big[|Y_n|^{p\delta^{N-n}}+|Z_n|^{p\delta^{N-n}}\\
&\qquad\qquad+|L_{n+1}|^{p\delta^{N-n}}\big]<\infty\bigg\}.
\end{aligned}
\]
Here $Y_n,Z_n$ are $\mathcal F_n$-measurable and $L_{n+1}$ is $\mathcal F_{n+1}$-measurable. The analogous forward space on $\overline{\mathbb F}$ is defined by replacing $\mathcal F_n$ with $\overline{\mathcal F}_n$. If $p\delta^N\geq2$, all components of a triple in $\widehat L_{\mathcal F}^{p,\delta}(0,N)$ are square integrable.

\subsection{Mean-field notation and Wasserstein distance}

Let $(\widetilde\Omega,\widetilde{\mathcal F},\widetilde{\mathbb P})$ be an independent copy of $(\Omega,\mathcal F,\mathbb P)$, and consider the product space
\[
\begin{aligned}
(\overline\Omega,\overline{\mathcal F},\overline{\mathbb P})
=(\Omega\times\widetilde\Omega,\mathcal F\otimes\widetilde{\mathcal F}, \mathbb P\otimes\widetilde{\mathbb P}).
\end{aligned}
\]
We denote the copy of a random variable $X$ on $\widetilde\Omega$ by $\widetilde X$. The operator $\widetilde{\mathbb E}$ integrates over the copy while keeping the original variable fixed. Namely,
\[
\widetilde{\mathbb E}[\Psi(\omega,\widetilde\omega)]
=\int_{\widetilde\Omega}\Psi(\omega,\widetilde\omega)\,\widetilde{\mathbb P}(d\widetilde\omega).
\]
We denote the distribution law of a random variable $X$ by $\mathcal L(X)$.

For $d\geq1$, let $\mathcal P_2(\mathbb R^d)$ be the probability measures on $\mathbb R^d$ with finite second moments. Write $\Pi(\mu,\nu)$ for the couplings of $\mu,\nu\in\mathcal P_2(\mathbb R^d)$. Their $2$-Wasserstein distance is
\[
\mathcal W_2(\mu,\nu)
=\inf_{\pi\in\Pi(\mu,\nu)}
\left(\int_{\mathbb R^d\times\mathbb R^d}|x-y|^2\,\pi(dx,dy)\right)^{1/2}.
\]
The space $(\mathcal P_2(\mathbb R^d),\mathcal W_2)$ is complete. Throughout, $b,\sigma,l$ depend on the joint law $\mathcal L(X_n,u_n)$, while $\Phi$ depends on $\mathcal L(X_N)$.

For the random probability measure in the mean-field BS$\Delta$E, define
\[
\mathcal L(\varphi_{n,y,z})(\omega)(A)
=\widetilde{\mathbb P}\big(\widetilde\omega:\varphi(\omega,\widetilde\omega,n,\widetilde y_n,\widetilde z_n)\in A\big),
\]
 for each Borel set $A\subset\mathbb R^d$.
Let $\widetilde{\mathcal F}_n$ be the copied filtration and define the product filtration by $\overline{\mathcal F}_n=\mathcal F_n\otimes\widetilde{\mathcal F}_n$.

\subsection{Lions derivatives}

For $F:\mathcal P_2(\mathbb R^d)\to\mathbb R$, define its lift by $\widetilde F(X)=F(\mathcal L(X))$, $X\in L^2(\Omega;\mathbb R^d)$. We call $F$ Lions differentiable if the lift is Fr\'echet differentiable and, whenever $\mathcal L(X)=\mu$, there is a measurable map $\partial_\mu F(\mu):\mathbb R^d\to\mathbb R^d$ such that
\[
D\widetilde F(X)[Y]=\mathbb E[\partial_\mu F(\mu)(X)\cdot Y],\qquad Y\in L^2(\Omega;\mathbb R^d).
\]

For a scalar coefficient $\phi(n,x,u,\xi)$, let $\xi=\mathcal L(X,U)\in\mathcal P_2(\mathbb R^n\times\mathbb R^k)$. Its Lions derivative with respect to the joint law has state and control components, denoted by $\phi_\mu(n,x,u,\xi)(\widetilde X)$ and $\phi_\nu(n,x,u,\xi)(\widetilde U)$. The dependence on the other coordinate of the copied pair is suppressed. Thus, for perturbations $V,W$,
\[
\begin{aligned}
\left.\frac{d}{d\varepsilon}\phi\big(n,x,u,\mathcal L(X+\varepsilon V,U+\varepsilon W)\big)\right|_{\varepsilon=0}
={}&\widetilde{\mathbb E}\big[\phi_\mu(n,x,u,\xi)(\widetilde X)\cdot\widetilde V
+\phi_\nu(n,x,u,\xi)(\widetilde U)\cdot\widetilde W\big].
\end{aligned}
\]
For the terminal cost $\Phi(x,\mu)$ with $\mu=\mathcal L(X)$, the derivative is
\[
\left.\frac{d}{d\varepsilon}\Phi\big(x,\mathcal L(X+\varepsilon V)\big)\right|_{\varepsilon=0}
=\widetilde{\mathbb E}\left[\Phi_\mu(x,\mu)(\widetilde X)\cdot\widetilde V\right].
\]
These conventions are used throughout.

\section{Backward stochastic difference equations with mean-field}

The adjoint equation is a mean-field BS$\Delta$E. We first establish existence and uniqueness for the auxiliary class whose generators contain law-dependent and fractional-noise history terms.

Let $a>b>1$ and $\delta\in(0,1)$ satisfy $a\delta^N\geq b$ and $b\delta^N\geq1$. Consider
\begin{align}\label{bsde}
\left\{\begin{aligned}
y_n+z_n\eta_n={}&y_{n+1}+f(n+1,y_{n+1},z_{n+1},\mathcal L(\varphi_{n+1,y,z}))\\
&+g(n+1,y_{n+1},z_{n+1})\mathbb E^{\mathcal F_{n+1}}[\xi_{n+1}^H]\\
&+\widetilde{\mathbb E}\left[h(n+1,\widetilde y_{n+1},\widetilde z_{n+1})\widetilde\xi_{n+1}^H\right]-L_{n+1},\\
y_N={}&y,\qquad z_N=z.
\end{aligned}\right.
\end{align}
Here, the terminal values satisfy $y,z\in L^{2b}(\mathcal F_N)$,
\[
\begin{aligned}
f:&\ \Omega\times[0,N]\times\mathbb R^n\times\mathbb R^{n\times m}
\times\mathcal P_2(\mathbb R^n)\to\mathbb R^n,\\
g:&\ \Omega\times[0,N]\times\mathbb R^n\times\mathbb R^{n\times m}
\to\mathbb R^{n\times m},\\
h:&\ \Omega\times\Omega\times[0,N]\times\mathbb R^n\times\mathbb R^{n\times m}
\to\mathbb R^{n\times m},\\
\varphi:&\ \Omega\times\Omega\times[0,N]\times\mathbb R^n\times\mathbb R^{n\times m}
\to\mathbb R^n.
\end{aligned}
\]
Write $\widetilde h(n,y,z)=h(\omega,\widetilde\omega,n,y,z)$, and interpret $\mathcal L(\varphi_{n,y,z})$ as in Section 2. We impose the following assumptions:
\begin{itemize}
\item[(H2.1)] The processes $f,g,h,\varphi$ are adapted. For all admissible arguments,
\[
f(\cdot,y,z,\mu),\ g(\cdot,y,z)\in L_{\mathcal F}^{2a,\delta}(0,N),\qquad
h(\cdot,y,z),\ \varphi(\cdot,y,z)\in L_{\overline{\mathcal F}}^{2a,\delta}(0,N).
\]
\item[(H2.2)] There exists $L>0$ such that
\[
\begin{aligned}
&|f(n,y_1,z_1,\mu_1)-f(n,y_2,z_2,\mu_2)|+|g(n,y_1,z_1)-g(n,y_2,z_2)|\\
&\quad+|h(n,y_1,z_1)-h(n,y_2,z_2)|+|\varphi(n,y_1,z_1)-\varphi(n,y_2,z_2)|\\
&\leq L\big(|y_1-y_2|+|z_1-z_2|+\mathcal W_2(\mu_1,\mu_2)\big),
\end{aligned}
\]
a.s., for all $(y_i,z_i,\mu_i)$, $i=1,2$, and $n\in[0,N]$.
\end{itemize}

\begin{theorem}
Assume $a>b>1$, $\delta\in(0,1)$, $a\delta^N\geq b$, and $b\delta^N\geq1$. Under (H2.1)--(H2.2), for each $y,z\in L^{2b}(\mathcal F_N)$, BS$\Delta$E (\ref{bsde}) has a unique adapted solution $(Y,Z,L)\in\widehat L_{\mathcal F}^{2b,\delta}(0,N)$. In particular, all components are square integrable.
\end{theorem}
\begin{proof}
We first construct $(y_{N-1},z_{N-1},L_N)$. Set
\[
\begin{aligned}
\Theta_N=&y+f(N,y,z,\mathcal L(\varphi_{N,y,z}))+g(N,y,z)\mathbb E^{\mathcal F_N}[\xi_N^H]+\widetilde{\mathbb E}[h(N,\widetilde y,\widetilde z)\widetilde\xi_N^H],\\
\qquad M_{N,k}=&\mathbb E^{\mathcal F_k}[\Theta_N].
\end{aligned}
\]
By (H2.1)--(H2.2) and H\"older's inequality, $\Theta_N\in L^\rho(\mathcal{F}_N)$ for $2b\delta<\rho<2b$. Fix such a $\rho$, the Galtchouk--Kunita--Watanabe decomposition gives
\[
\begin{aligned}
y_{N-1}&=M_{N,N-1},\qquad
z_{N-1}=\mathbb E^{\mathcal F_{N-1}}[M_{N,N}\eta_{N-1}],\\
L_N&=M_{N,N}-y_{N-1}-z_{N-1}\eta_{N-1}.
\end{aligned}
\]
Since $\rho>2b\delta$, H\"older's and conditional Jensen's inequalities give $y_{N-1},z_{N-1}\in L^{2b\delta}(\mathcal F_{N-1})$ and $L_N\in L^{2b\delta}(\mathcal F_N)$. Uniqueness follows from the uniqueness of the decomposition.

For the induction step, suppose
\[
y_{n+1},z_{n+1}\in L^{2b\delta^{N-n-1}}(\mathcal F_{n+1}).
\]
By (H2.1)--(H2.2) and Gaussian moment bounds,
\[
\begin{aligned}
\Theta_{n+1}={}&y_{n+1}+f(n+1,y_{n+1},z_{n+1},\mathcal L(\varphi_{n+1,y,z}))\\
&+g(n+1,y_{n+1},z_{n+1})\mathbb E^{\mathcal F_{n+1}}[\xi_{n+1}^H]\\
&+\widetilde{\mathbb E}[h(n+1,\widetilde y_{n+1},\widetilde z_{n+1})\widetilde\xi_{n+1}^H]
\end{aligned}
\]
belongs to $L^{\rho_n}$ for every $\rho_n<2b\delta^{N-n-1}$. Choose $2b\delta^{N-n}<\rho_n<2b\delta^{N-n-1}$ and set $M_{n+1,k}=\mathbb E^{\mathcal F_k}[\Theta_{n+1}]$. Decomposing $M_{n+1,n+1}$ gives
\[
y_n=M_{n+1,n},\quad z_n=\mathbb E^{\mathcal F_n}[M_{n+1,n+1}\eta_n],\quad L_{n+1}=M_{n+1,n+1}-y_n-z_n\eta_n.
\]
Since $\rho_n>2b\delta^{N-n}$ and $\eta_n$ has moments of every order, H\"older's and conditional Jensen's inequalities yield
\[
y_n,z_n\in L^{2b\delta^{N-n}}(\mathcal F_n),\qquad
L_{n+1}\in L^{2b\delta^{N-n}}(\mathcal F_{n+1}).
\]
Uniqueness follows at each step from the conditional decomposition. Backward induction completes the proof.
\end{proof}

\section{A maximum principle}

Consider the discrete-time mean-field control problem
\begin{align}\label{state}
\left\{\begin{array}{ll}
X_{n+1}={}&X_n+b(n,X_n,u_n,\mathcal L(X_n,u_n))\\
&+\sigma(n,X_n,u_n,\mathcal L(X_n,u_n))\xi_n^H,\quad 0\leq n\leq N-1,
\\X_0=x,
\end{array}\right.
\end{align}
with cost functional
\begin{align}\label{cost}
J(u)=\mathbb{E}\left[\sum_{n=0}^{N-1}l(n,X_n,u_n,\mathcal{L}(X_n,u_n))+\Phi(X_N,\mathcal{L}(X_N))\right].
\end{align}
Here, $x\in L^{2a}(\mathcal F_0)$ is independent of $\{\xi_n^H\}$, and the coefficients have domains and ranges
\begin{align*}
&b:\Omega\times [0,N]\times\mathbb{R}^n\times\mathbb{R}^k\times\mathcal{P}_2(\mathbb{R}^n\times\mathbb{R}^k)\to\mathbb{R}^n,
\\
&\sigma:\Omega\times [0,N]\times\mathbb{R}^n\times\mathbb{R}^k\times\mathcal{P}_2(\mathbb{R}^n\times\mathbb{R}^k)\to\mathbb{R}^{n\times m},
\\
&l:\Omega\times [0,N]\times\mathbb{R}^n\times\mathbb{R}^k\times\mathcal{P}_2(\mathbb{R}^n\times\mathbb{R}^k)\to\mathbb{R},
\\
&\Phi:\Omega\times\mathbb{R}^n\times\mathcal{P}_2(\mathbb{R}^n)\to\mathbb{R}.
\end{align*}

Let $\mathbb U$ be the set of admissible, adapted controls $\boldsymbol{u}=(u_n)_{0\le n\le N-1}\in L_{\mathcal F}^{2a,\delta}(0,N-1)$ taking values in a closed convex set $\mathbf U\subset\mathbb R^k$. We seek $u^*\in\mathbb U$ such that
\begin{align*}
J(u^*)=\inf_{u\in\mathbb{U}}J(u).
\end{align*}

For notation simplify without lossing the generality, we assume $n=m=k=1$. We give the following assumptions
\begin{enumerate}
	\item[(H3.1)] The coefficients $b$ and $\sigma$ are adapted: for every $x,u\in\mathbb R$ and $\xi\in\mathcal P_2(\mathbb R^2)$,
\[
b(\cdot,x,u,\xi),\ \sigma(\cdot,x,u,\xi)\in L_{\mathcal F}^{2a,\delta}(0,N-1).
\]

\item[(H3.2)] For $\phi=b,\sigma$, the map
$\phi(n,x,u,\xi)$ is continuously differentiable with respect
to $(x,u,\xi)$. Moreover, there exists a constant $L>0$ such that
\begin{align*}
&|\phi(n,x_1,u_1,\xi_1)-\phi(n,x_2,u_2,\xi_2)|\\
&\qquad\leq L\left(|x_1-x_2|+|u_1-u_2|
+\mathcal W_2(\xi_1,\xi_2)\right),
\end{align*}
for all $n=0,\ldots,N-1$, $x_i,u_i\in\mathbb R$, and $\xi_i\in\mathcal P_2(\mathbb R^2)$. Also,
\begin{align*}
&|\phi_x(n,x,u,\xi)|+|\phi_u(n,x,u,\xi)|\\
&\quad+|\phi_\mu(n,x,u,\xi)(\widetilde x)|
+|\phi_\nu(n,x,u,\xi)(\widetilde u)|\leq L
\end{align*}
for all $n=0,\ldots,N-1$, $x,u,\widetilde x,\widetilde u\in\mathbb R$, and $\xi\in\mathcal P_2(\mathbb R^2)$, almost surely.

\item[(H3.3)] The running cost $l(n,x,u,\xi)$ is differentiable in $(x,u,\xi)$ and the terminal cost $\Phi(x,\mu)$ is differentiable in $(x,\mu)$. For all fixed $x,u,\tilde{x},\tilde{u},\mu,\xi$,
\[
l(\cdot,x,u,\xi),\ l_x(\cdot,x,u,\xi),\ l_u(\cdot,x,u,\xi),\ l_\mu(\cdot,x,u,\xi)(\tilde x),\ l_\nu(\cdot,x,u,\xi)(\tilde u)\in L_{\mathcal F}^{2a,\delta}(0,N),
\]
and $\Phi_x(x,\mu)$ and $\Phi_\mu(x,\mu)(\tilde x)$ belong to $L^{2b}(\mathcal F_N)$.

\item[(H3.4)] There exists a constant $L>0$ such that 
\begin{align*}
&|l_x(n,x_1,u_1,\xi_1)-l_x(n,x_2,u_2,\xi_2)|
+|l_u(n,x_1,u_1,\xi_1)-l_u(n,x_2,u_2,\xi_2)|\\
&+|l_\mu(n,x_1,u_1,\xi_1)(\widetilde x_1)-l_\mu(n,x_2,u_2,\xi_2)(\widetilde x_2)|\\
&+|l_\nu(n,x_1,u_1,\xi_1)(\widetilde u_1)-l_\nu(n,x_2,u_2,\xi_2)(\widetilde u_2)|\\
&\leq L\big(|x_1-x_2|+|u_1-u_2|+|\widetilde x_1-\widetilde x_2|\\
&\qquad+|\widetilde u_1-\widetilde u_2|+\mathcal W_2(\xi_1,\xi_2)\big),
\end{align*}
and
\begin{align*}
&|\Phi_x(x_1,\mu_1)-\Phi_x(x_2,\mu_2)|+|\Phi_\mu(x_1,\mu_1)(\tilde x_1)
-\Phi_\mu(x_2,\mu_2)(\tilde x_2)|\\
&\leq L\left(
|x_1-x_2|+\mathcal W_2(\mu_1,\mu_2)
+|\tilde x_1-\tilde x_2|
\right), 
\end{align*}
a.s., for all $n=0,\ldots,N-1$, $\widetilde x,\widetilde x_i,\widetilde u,\widetilde u_i\in\mathbb R$, $\xi_i\in\mathcal P_2(\mathbb R^2)$, and $\mu_i\in\mathcal P_2(\mathbb R)$, $i=1,2$.
\item[(H3.5)] At the terminal time, the coefficients vanish:
\[
b(N,x,u,\mu)=\sigma(N,x,u,\mu)=0,\qquad l(N,x,u,\mu)=0,
\]
for all $(x,u,\mu)$.
\end{enumerate}

We now establish well-posedness of the state equation.
\begin{lemma}
Under (H3.1)--(H3.3), for every $u\in\mathbb U$, the state equation (\ref{state}) has a unique solution $X\in L_{\mathcal F}^{2a,\delta}(0,N)$.
\end{lemma}
\begin{proof}
By (H3.1)--(H3.2), the coefficients have linear growth in
$(x,u)$, uniformly with respect to the joint law. If
$X_n\in L^{2a\delta^n}(\mathcal F_n)$, then H\"older's
inequality and the finiteness of Gaussian moments yield
\[
\begin{aligned}
\mathbb E|X_{n+1}|^{2a\delta^{n+1}}
\leq C_n\big(&1+\mathbb E|X_n|^{2a\delta^n}
+\mathbb E|u_n|^{2a\delta^n}\\
&+\mathbb E|b(n,0,0,\delta_0)|^{2a\delta^n}
+\mathbb E|\sigma(n,0,0,\delta_0)|^{2a\delta^n}\big)
<\infty.
\end{aligned}
\]
Since $X_0=x\in L^{2a}(\mathcal F_0)$ and
$u\in L_{\mathcal F}^{2a,\delta}(0,N-1)$, forward induction
establishes existence and the required moment bounds.

For uniqueness, let $X$ and $\widetilde X$ be two solutions
corresponding to the same control. By the Lipschitz condition
and the coupling estimate for $\mathcal W_2$, we have
\[
\mathbb E|X_{n+1}-\widetilde X_{n+1}|^{2a\delta^{n+1}}
\leq C_n\left(
\mathbb E|X_n-\widetilde X_n|^{2a\delta^n}
\right)^\delta.
\]
Since $X_0=\widetilde X_0$, induction yields
$X_n=\widetilde X_n$ almost surely for all $n$.
\end{proof}

Fix $u\in\mathbb U$ and $\varepsilon\in(0,1)$, and define
\begin{align*}
u_n^\varepsilon=(1-\varepsilon)u^*_n+\varepsilon u_n:=u^*_n+\varepsilon v_n.
\end{align*}
For $\phi=b,\sigma,l,b_x,\sigma_x,l_x,b_u,\sigma_u,l_u$, set
\begin{align*}
\phi^*(n)=\phi(n,X^*_n,u^*_n,\mathcal{L}(X_n^*,u_n^*)),\\
\phi^\varepsilon(n)=\phi(n,X^\varepsilon_n,u^\varepsilon_n,\mathcal{L}(X_n^\varepsilon,u_n^\varepsilon)),
\end{align*}
We also set
\[
\theta_n=(X_n^*,u_n^*,\mathcal L(X_n^*,u_n^*)).
\]

Define the variational equation by
\begin{align*}
\left\{\begin{array}{ll}
V_{n+1}={}&V_n+b_x^*(n)V_n+b_u^*(n)v_n+\widetilde{\mathbb E}\left[b_\mu^*(n,\theta_n)(\widetilde X_n^*)\widetilde V_n
+b_\nu^*(n,\theta_n)(\widetilde u_n^*)\widetilde v_n\right]\\
&+\Bigg[\sigma_x^*(n)V_n+\sigma_u^*(n)v_n\\
&\qquad+\widetilde{\mathbb E}\left[\sigma_\mu^*(n,\theta_n)(\widetilde X_n^*)\widetilde V_n
+\sigma_\nu^*(n,\theta_n)(\widetilde u_n^*)\widetilde v_n\right]\Bigg]\xi_n^H,\\
&\hspace{8em} n=0,\ldots,N-1,
\\V_0=0.
\end{array}\right.
\end{align*}
Then we give the convergence result.
\begin{lemma}\label{lem3}
Let $X^\varepsilon,X^*$ be the state processes associated with $u^\varepsilon,u^*$, respectively. Then
\begin{align*}
\sum_{n=0}^N\mathbb{E}|X_n^\varepsilon-X^*_n|^2\le O(\varepsilon^2),
\end{align*}
and
\begin{align}\label{3.4}
\lim_{\varepsilon\to 0}\sum_{n=0}^N\mathbb{E}\left|\frac{X^\varepsilon_n-X^*_n}{\varepsilon
}-V_n\right|^2=0.
\end{align}
\end{lemma}
\begin{proof}
Set $\delta X_n^\varepsilon=X_n^\varepsilon-X_n^*$.
The coupling of $(X_n^\varepsilon,u_n^\varepsilon)$ and
$(X_n^*,u_n^*)$ gives
\begin{equation}\label{W2-variation-estimate}
\mathcal W_2\left(
\mathcal L(X_n^\varepsilon,u_n^\varepsilon),
\mathcal L(X_n^*,u_n^*)\right)
\leq
\left(\mathbb E|\delta X_n^\varepsilon|^2
+\varepsilon^2\mathbb E|v_n|^2\right)^{1/2}.
\end{equation}
By (H3.2), for $\phi=b,\sigma$,
\[
|\phi^\varepsilon(n)-\phi^*(n)|
\leq L\left(
|\delta X_n^\varepsilon|+\varepsilon|v_n|
+\mathcal W_2(\mathcal L(X_n^\varepsilon,u_n^\varepsilon),
\mathcal L(X_n^*,u_n^*))\right).
\]
Thus,
\[
\mathbb E|\phi^\varepsilon(n)-\phi^*(n)|^{2a\delta^n}
\leq C\left(
\mathbb E|\delta X_n^\varepsilon|^{2a\delta^n}
+\varepsilon^{2a\delta^n}\mathbb E|v_n|^{2a\delta^n}
\right).
\]
The state difference equation then yield
\[
\begin{aligned}
\mathbb E|\delta X_{n+1}^\varepsilon|^{2a\delta^{n+1}}
\leq C_n\Big[&
\left(\mathbb E|\delta X_n^\varepsilon|^{2a\delta^n}\right)^\delta\\
&+\varepsilon^{2a\delta^{n+1}}
\left(\mathbb E|v_n|^{2a\delta^n}\right)^\delta
\Big].
\end{aligned}
\]
Here $C_n$ incorporates the finite Gaussian moment
$\mathbb E|\xi_n^H|^{2a\delta^{n+1}/(1-\delta)}$.
Since $\delta X_0^\varepsilon=0$, forward induction gives
\[
\mathbb E|\delta X_n^\varepsilon|^{2a\delta^n}
\le O(\varepsilon^{2a\delta^n}),
\qquad n=0,\ldots,N.
\]
Consequently,
\[
\sum_{n=0}^N\mathbb E|X_n^\varepsilon-X_n^*|^2
\le O(\varepsilon^2).
\]
The same induction, applied to the variational equation, gives
$V_n\in L^{2a\delta^n}$.

For $\lambda\in[0,1]$, define
\[
\begin{gathered}
X_n^{\varepsilon,\lambda}
=X_n^*+\lambda(X_n^\varepsilon-X_n^*),
\qquad
u_n^{\varepsilon,\lambda}=u_n^*+\lambda\varepsilon v_n,\\
\widetilde X_n^{\varepsilon,\lambda}
=\widetilde X_n^*
+\lambda(\widetilde X_n^\varepsilon-\widetilde X_n^*),
\qquad
\widetilde u_n^{\varepsilon,\lambda}
=\widetilde u_n^*+\lambda\varepsilon\widetilde v_n,\\
\theta_n^{\varepsilon,\lambda}
=\left(X_n^{\varepsilon,\lambda},
u_n^{\varepsilon,\lambda},
\mathcal L(X_n^{\varepsilon,\lambda},u_n^{\varepsilon,\lambda})\right).
\end{gathered}
\]
For $\phi=b,\sigma$, define
\[
\begin{gathered}
\widetilde\phi_x^\varepsilon(n)
=\int_0^1\phi_x(n,\theta_n^{\varepsilon,\lambda})\,d\lambda,
\qquad
\widetilde\phi_u^\varepsilon(n)
=\int_0^1\phi_u(n,\theta_n^{\varepsilon,\lambda})\,d\lambda,\\
\widetilde\phi_\mu^\varepsilon(n)
=\int_0^1\phi_\mu(n,\theta_n^{\varepsilon,\lambda})
(\widetilde X_n^{\varepsilon,\lambda})\,d\lambda,\\
\widetilde\phi_\nu^\varepsilon(n)
=\int_0^1\phi_\nu(n,\theta_n^{\varepsilon,\lambda})
(\widetilde u_n^{\varepsilon,\lambda})\,d\lambda.
\end{gathered}
\]
Then the error
$\widehat X_n^\varepsilon=(X_n^\varepsilon-X_n^*)/\varepsilon-V_n$
satisfies
\begin{align}\label{mo3.5}
\widehat X_{n+1}^\varepsilon
={}&[1+b_x^*(n)]\widehat X_n^\varepsilon
+\widetilde{\mathbb E}\left[
b_\mu^*(n,\theta_n)(\widetilde X_n^*)
\widetilde{\widehat X}_n^\varepsilon\right]
+\mathcal R_b^\varepsilon(n)\notag\\
&+\left\{\sigma_x^*(n)\widehat X_n^\varepsilon
+\widetilde{\mathbb E}\left[
\sigma_\mu^*(n,\theta_n)(\widetilde X_n^*)
\widetilde{\widehat X}_n^\varepsilon\right]
+\mathcal R_\sigma^\varepsilon(n)\right\}\xi_n^H,
\end{align}
where, for $\phi=b,\sigma$,
\begin{align*}
\mathcal R_\phi^\varepsilon(n)
={}&\left[\widetilde\phi_x^\varepsilon(n)-\phi_x^*(n)\right]
\frac{X_n^\varepsilon-X_n^*}{\varepsilon}
+\left[\widetilde\phi_u^\varepsilon(n)-\phi_u^*(n)\right]v_n\\
&+\widetilde{\mathbb E}\left[
\left(\widetilde\phi_\mu^\varepsilon(n)
-\phi_\mu^*(n,\theta_n)(\widetilde X_n^*)\right)
\frac{\widetilde X_n^\varepsilon-\widetilde X_n^*}{\varepsilon}
\right]\\
&+\widetilde{\mathbb E}\left[
\left(\widetilde\phi_\nu^\varepsilon(n)
-\phi_\nu^*(n,\theta_n)(\widetilde u_n^*)\right)
\widetilde v_n\right].
\end{align*}

By the coupling estimate, $\theta_n^{\varepsilon,\lambda}
\to\theta_n^*$ in probability, uniformly in $\lambda$.
The joint continuity and boundedness of the derivatives in
(H3.2) therefore imply that each averaged derivative difference
in $\mathcal R_\phi^\varepsilon(n)$ is uniformly bounded and
converges to zero in probability. To establish convergence of
the remainders, we use the strict moment gap
$2a\delta^n>2b\delta^n$. Indeed, for any such derivative
difference $D^\varepsilon$ and its corresponding difference
quotient or control variation $Q^\varepsilon$, H\"older's
inequality gives
\[
\begin{aligned}
\mathbb E|D^\varepsilon Q^\varepsilon|^{2b\delta^n}
\leq
\left(\mathbb E|Q^\varepsilon|^{2a\delta^n}\right)^{b/a}\times
\left(\mathbb E|D^\varepsilon|^{
\frac{2ab}{a-b}\delta^n}\right)^{(a-b)/a}.
\end{aligned}
\]
The first factor is uniformly bounded. For any $s>0$,
uniform boundedness and convergence in probability imply
\[
\mathbb E|D^\varepsilon|^s
\leq r^s+C^s\mathbb P(|D^\varepsilon|>r),
\qquad r>0.
\]
Letting $\varepsilon\to0$ and then $r\to0$ shows that the
second factor converges to zero. The same argument applies
to the copied variables, with Jensen's inequality handling
the copied expectations. Thus,
\[
\mathbb E|\mathcal R_b^\varepsilon(n)|^{2b\delta^n}
+\mathbb E|\mathcal R_\sigma^\varepsilon(n)|^{2b\delta^n}
\longrightarrow0.
\]

Using the boundedness of the Lions derivatives, Jensen's
inequality and H\"older's inequality, we obtain
\begin{align}\label{mo3.6}
\mathbb E|\widehat X_{n+1}^\varepsilon|^{2b\delta^{n+1}}
\leq C_n\Big[&
\left(\mathbb E|\widehat X_n^\varepsilon|^{2b\delta^n}\right)^\delta
+\left(\mathbb E|\mathcal R_b^\varepsilon(n)|^{2b\delta^n}\right)^\delta
+\left(\mathbb E|\mathcal R_\sigma^\varepsilon(n)|^{2b\delta^n}\right)^\delta
\Big].
\end{align}
Since $\widehat X_0^\varepsilon=0$, induction gives
\[
\mathbb E|\widehat X_n^\varepsilon|^{2b\delta^n}
\longrightarrow0,
\qquad n=0,\ldots,N.
\]
Finally, since $b\delta^N\geq1$,
\[
\begin{aligned}
\sum_{n=0}^N\mathbb E|\widehat X_n^\varepsilon|^2
&\leq
\sum_{n=0}^N
\left(\mathbb E|\widehat X_n^\varepsilon|^{2b\delta^n}
\right)^{1/(b\delta^n)}
\longrightarrow0.
\end{aligned}
\]
This proves (\ref{3.4}).
\end{proof}

We now state the SMP for the control problem (\ref{state})--(\ref{cost}).
\begin{theorem}
Assume (H3.1)--(H3.5) hold, and let $u^*$ be optimal with state process $X^*$. Let $(p,q,L)$ be the solution to the following BS$\Delta$E,
\begin{align*}
\left\{\begin{array}{ll}
p_n+q_n\eta_n+ L_{n+1}=p_{n+1}+b_x^*(n+1)p_{n+1}+\beta(n+1,n+1)\sigma_x^*(n+1)q_{n+1}
\\[3pt]
\qquad\qquad\qquad+l_x^*(n+1)+\sigma_x^*(n+1)p_{n+1}\mathbb{E}^{\mathcal{F}_{n+1}}[\xi_{n+1}^H]
\\[3pt]
\qquad\qquad\qquad+\tilde{\mathbb{E}}\Big[\tilde{b}_\mu^*(n+1)(X_{n+1}^*)\tilde{p}_{n+1}+\beta(n+1,n+1)\tilde{\sigma}_\mu^*(n+1)\tilde{q}_{n+1}
\\[3pt]
\qquad\qquad\qquad\qquad+\tilde{l}_\mu^*(n+1)(X^*_{n+1})+\tilde{\sigma}^*_\mu(n+1)(X_{n+1}^*)\tilde{p}_{n+1}\tilde{\xi}^H_{n+1}\Big],\quad n\in[0,N-1],
\\[3pt]
p_N=\Phi_x(X^*_N,\mathcal{L}(X^*_N))+\tilde{\mathbb{E}}\left[\Phi_\mu(\tilde{X}_N^*,\mathcal{L}(X^*_N))(X^*_N)\right],
\\[3pt]
q_N=0.
\end{array}\right.
\end{align*}
Then the following variational inequality holds:
\begin{align*}
\Bigg\{&b_u^*(n)p_n+\sigma_u^*(n)p_n\sum_{k=0}^{n-1}\gamma(n,k)\xi_k^H+\beta(n,n)\sigma_u^*(n)q_n+l_u^*(n)\\
&+\tilde{\mathbb{E}}\bigg[\tilde{b}_\nu^*(n,\tilde{\theta}_n)(u_n^*)\tilde{p}_n+\tilde{\sigma}_\nu^*(n,\tilde{\theta}_n)(u_n^*)\tilde{p}_n
\sum_{k=0}^{n-1}\gamma(n,k)\tilde{\xi}_k^H
\\
&\qquad+\beta(n,n)\tilde{\sigma}_\nu^*(n,\tilde{\theta}_n)(u_n^*)\tilde{q}_n+\tilde{l}_\nu^*(n,\tilde{\theta}_n)(u_n^*)\bigg]\Bigg\}\cdot(u_n-u^*_n)\ge 0,
\end{align*}
a.s.,  for $n=0,\ldots,N-1$ and all $u_n\in\mathbf U$, where $\gamma(n,k)$ is defined in (\ref{gamma-definition}).
\end{theorem}
\begin{proof}
The adjoint BS$\Delta$E has a unique solution by the well-posedness theorem in Section 3. By Lemma \ref{lem3}, the directional derivative of the cost at $u^*$ is
\begin{align}\label{3.6}
&\left.\frac{d}{d\varepsilon}J(u^*+\varepsilon v)\right|_{\varepsilon=0}
\notag\\
=&\mathbb E\Bigg[\sum_{n=0}^{N-1}\Bigg\{l_x^*(n)V_n+l_u^*(n)v_n+\widetilde{\mathbb E}\left[l_\mu^*(n,\theta_n)(\widetilde X_n^*)\widetilde V_n
+l_\nu^*(n,\theta_n)(\widetilde u_n^*)\widetilde v_n\right]\Bigg\}
\notag\\
&+\Phi_x(X_N^*,\mathcal L(X_N^*))V_N
+\widetilde{\mathbb E}\left[\Phi_\mu(X_N^*,\mathcal L(X_N^*))(\widetilde X_N^*)\widetilde V_N\right]\Bigg].
\end{align}

Applying the discrete product identity to $p_nV_n$, we obtain
\begin{align}\label{3.7}
\Delta(p_nV_n)
=&p_{n+1}V_{n+1}-p_nV_n\notag\\
=&-V_{n+1}\Big[
b_x^*(n+1)p_{n+1}
+\beta(n+1,n+1)\sigma_x^*(n+1)q_{n+1}
+l_x^*(n+1)\notag\\
&\qquad\qquad
+\sigma_x^*(n+1)p_{n+1}
\mathbb{E}^{\mathcal{F}_{n+1}}[\xi_{n+1}^H]
\Big]\notag\\
&-V_{n+1}\tilde{\mathbb{E}}\Big[
\tilde{b}_\mu^*(n+1)(X_{n+1}^*)\tilde{p}_{n+1}
+\beta(n+1,n+1)\tilde{\sigma}_\mu^*(n+1)\tilde{q}_{n+1}
\notag\\
&\qquad\qquad
+\tilde{l}_\mu^*(n+1)(X_{n+1}^*)
+\tilde{\sigma}_\mu^*(n+1)(X_{n+1}^*)
\tilde{p}_{n+1}\tilde{\xi}_{n+1}^H
\Big]\notag\\
&+V_{n+1}(q_n\eta_n+L_{n+1})\notag\\
&+p_n\Big[
b_x^*(n)V_n
+\tilde{\mathbb{E}}\big[
b_\mu^*(n,\theta_n)(\tilde{X}_n^*)\tilde{V}_n
\big]
+b_u^*(n)v_n
\notag\\
&\qquad\qquad
+\tilde{\mathbb{E}}\big[
b_\nu^*(n,\theta_n)(\tilde{u}_n^*)\tilde{v}_n
\big]\Big]\notag\\
&+p_n\Big[
\sigma_x^*(n)V_n
+\tilde{\mathbb{E}}\big[
\sigma_\mu^*(n,\theta_n)(\tilde{X}_n^*)\tilde{V}_n
\big]
+\sigma_u^*(n)v_n
\notag\\
&\qquad\qquad
+\tilde{\mathbb{E}}\big[
\sigma_\nu^*(n,\theta_n)(\tilde{u}_n^*)\tilde{v}_n
\big]\Big]\xi_n^H
\notag\\
=&-\left[
b_x^*(n+1)p_{n+1}V_{n+1}
-b_x^*(n)p_nV_n
\right]\notag\\
&-\left[
\sigma_x^*(n+1)p_{n+1}V_{n+1}
\mathbb{E}^{\mathcal{F}_{n+1}}[\xi_{n+1}^H]
-\sigma_x^*(n)p_nV_n\xi_n^H
\right]\notag\\
&-\beta(n+1,n+1)\sigma_x^*(n+1)q_{n+1}V_{n+1}\notag\\
&-\left\{
V_{n+1}\tilde{\mathbb{E}}\left[
\tilde{b}_\mu^*(n+1)(X_{n+1}^*)\tilde{p}_{n+1}
\right]
-p_n\tilde{\mathbb{E}}\left[
b_\mu^*(n,\theta_n)(\tilde{X}_n^*)\tilde{V}_n
\right]
\right\}\notag\\
&-\left\{
V_{n+1}\tilde{\mathbb{E}}\left[
\beta(n+1,n+1)\tilde{\sigma}_\mu^*(n+1)\tilde{q}_{n+1}
+\tilde{\sigma}_\mu^*(n+1)(X_{n+1}^*)
\tilde{p}_{n+1}\tilde{\xi}_{n+1}^H
\right]\right.\notag\\
&\qquad\left.
-p_n\tilde{\mathbb{E}}\left[
\sigma_\mu^*(n,\theta_n)(\tilde{X}_n^*)\tilde{V}_n
\right]\xi_n^H
\right\}\notag\\
&-V_{n+1}\left[
l_x^*(n+1)
+\tilde{\mathbb{E}}\left[
\tilde{l}_\mu^*(n+1)(X_{n+1}^*)
\right]
\right]\notag\\
&+(q_n\eta_n+L_{n+1})\Bigg\{
[1+b_x^*(n)]V_n
+\tilde{\mathbb{E}}\left[
b_\mu^*(n,\theta_n)(\tilde{X}_n^*)\tilde{V}_n
\right]\notag\\
&\qquad\qquad
+\left[
\sigma_x^*(n)V_n
+\tilde{\mathbb{E}}\left[
\sigma_\mu^*(n,\theta_n)(\tilde{X}_n^*)\tilde{V}_n
\right]\right]\xi_n^H
\Bigg\}\notag\\
&+(p_n+q_n\eta_n+L_{n+1})\Bigg\{
b_u^*(n)v_n
+\tilde{\mathbb{E}}\left[
b_\nu^*(n,\theta_n)(\tilde{u}_n^*)\tilde{v}_n
\right]\notag\\
&\qquad\qquad
+\left[
\sigma_u^*(n)v_n
+\tilde{\mathbb{E}}\left[
\sigma_\nu^*(n,\theta_n)(\tilde{u}_n^*)\tilde{v}_n
\right]\right]\xi_n^H
\Bigg\}.
\end{align}
The fractional-noise decomposition and the conditional orthogonality of $L_{n+1}$ give
\begin{align}\label{3.8}
\mathbb E[M_n\eta_n]&=\mathbb E[M_nL_{n+1}]=0,\notag\\
\mathbb E[M_n\xi_n^HL_{n+1}]
&=\mathbb E\left[M_n\mathbb E\left(\xi_n^HL_{n+1}\mid\mathcal F_n\right)\right]\notag\\
&=\mathbb E\left[M_n\sum_{k=0}^{n-1}\beta(n,k)\eta_k\mathbb E^{\mathcal F_n}[L_{n+1}]\right]
 +\mathbb E\left[M_n\mathbb E^{\mathcal F_n}[\beta(n,n)\eta_nL_{n+1}]\right]\notag\\
&=0,\notag\\
\mathbb E[M_n\eta_n\xi_n^H]
&=\mathbb E\left[M_n\mathbb E\left(\eta_n\xi_n^H\mid\mathcal F_n\right)\right]\notag\\
&=\mathbb E\left[M_n\sum_{k=0}^{n-1}\beta(n,k)\eta_k\mathbb E^{\mathcal F_n}[\eta_n]\right]
 +\mathbb E\left[M_n\mathbb E^{\mathcal F_n}[\beta(n,n)\eta_n^2]\right]\notag\\
&=\beta(n,n)\mathbb E[M_n].
\end{align}
for every square-integrable, $\mathcal F_n$-measurable random variable $M_n$.
Taking expectations in (\ref{3.7}) and summing over $n=0,\ldots,N-1$ gives
\begin{align}\label{3.9}
&\mathbb{E}\Bigg[
\Phi_x(X_N^*,\mathcal{L}(X_N^*))V_N
+\tilde{\mathbb{E}}\left[
\Phi_\mu(X_N^*,\mathcal{L}(X_N^*))
(\tilde{X}_N^*)\tilde{V}_N
\right]\Bigg]\notag\\
=&\mathbb{E}[p_NV_N]
=\mathbb{E}\left[\sum_{n=0}^{N-1}\Delta(p_nV_n)\right]\notag\\
=&-\mathbb{E}\sum_{n=0}^{N-1}\Bigg[
l_x^*(n)V_n
+\tilde{\mathbb{E}}\left[
l_\mu^*(n,\theta_n)(\tilde{X}_n^*)\tilde{V}_n
\right]
\Bigg]\notag\\
&+\mathbb{E}\sum_{n=0}^{N-1}\Bigg\{
p_n\Bigg[
b_u^*(n)v_n
+\tilde{\mathbb{E}}\left[
b_\nu^*(n,\theta_n)(\tilde{u}_n^*)\tilde{v}_n
\right]\Bigg]\notag\\
&\qquad\qquad
+\left[p_n\xi_n^H+\beta(n,n)q_n\right]
\Bigg[
\sigma_u^*(n)v_n
+\tilde{\mathbb{E}}\left[
\sigma_\nu^*(n,\theta_n)(\tilde{u}_n^*)\tilde{v}_n
\right]\Bigg]
\Bigg\}.
\end{align}
where (H3.5) and $V_0=0$ have been used.
Substituting (\ref{3.9}) into (\ref{3.6}) and using the fact
$\frac{d}{d\varepsilon}J(u^*+\varepsilon v)\Big|_{\varepsilon=0}\ge 0$, we obtain
\begin{align*}
\mathbb E\sum_{n=0}^{N-1}\Bigg\{&
l_u^*(n)+b_u^*(n)p_n
+\sigma_u^*(n)p_n\sum_{k=0}^{n-1}\gamma(n,k)\xi_k^H
+\beta(n,n)\sigma_u^*(n)q_n\\
&+\widetilde{\mathbb E}\Bigg[
\widetilde l_\nu^*(n,\widetilde\theta_n)(u_n^*)
+\widetilde b_\nu^*(n,\widetilde\theta_n)(u_n^*)\widetilde p_n\\
&\qquad\qquad
+\widetilde\sigma_\nu^*(n,\widetilde\theta_n)(u_n^*)
\left(\widetilde p_n\sum_{k=0}^{n-1}
\gamma(n,k)\widetilde\xi_k^H
+\beta(n,n)\widetilde q_n\right)
\Bigg]\Bigg\}\cdot v_n\geq0.
\end{align*}
By the optimality of $u^*$ and the convexity of $\mathbf U$,
this inequality holds for every admissible direction
$v=u-u^*$.

Now fix $n\in\{0,\ldots,N-1\}$ and $\bar u\in\mathbf U$.
For any $\mathcal A\in\mathcal F_n$, choose
\[
v_j=0,\quad j\neq n,\qquad
v_n=\mathbf 1_{\mathcal A}(\bar u-u_n^*).
\]
It follows that
\begin{align*}
\mathbb E\Bigg[\mathbf 1_{\mathcal A}\Bigg\{&
l_u^*(n)+b_u^*(n)p_n
+\sigma_u^*(n)p_n\sum_{k=0}^{n-1}\gamma(n,k)\xi_k^H
+\beta(n,n)\sigma_u^*(n)q_n\\
&+\widetilde{\mathbb E}\Bigg[
\widetilde l_\nu^*(n,\widetilde\theta_n)(u_n^*)
+\widetilde b_\nu^*(n,\widetilde\theta_n)(u_n^*)\widetilde p_n\\
&\qquad
+\widetilde\sigma_\nu^*(n,\widetilde\theta_n)(u_n^*)
\left(\widetilde p_n\sum_{k=0}^{n-1}
\gamma(n,k)\widetilde\xi_k^H
+\beta(n,n)\widetilde q_n\right)
\Bigg]\Bigg\}\cdot(\bar u-u_n^*)\Bigg]\geq0.
\end{align*}
Since $\mathcal A\in\mathcal F_n$ is arbitrary, we conclude that
\begin{align*}
\Bigg\{&
l_u^*(n)+b_u^*(n)p_n
+\sigma_u^*(n)p_n\sum_{k=0}^{n-1}\gamma(n,k)\xi_k^H
+\beta(n,n)\sigma_u^*(n)q_n\\
&+\widetilde{\mathbb E}\Bigg[
\widetilde l_\nu^*(n,\widetilde\theta_n)(u_n^*)
+\widetilde b_\nu^*(n,\widetilde\theta_n)(u_n^*)\widetilde p_n\\
&\qquad
+\widetilde\sigma_\nu^*(n,\widetilde\theta_n)(u_n^*)
\left(\widetilde p_n\sum_{k=0}^{n-1}
\gamma(n,k)\widetilde\xi_k^H
+\beta(n,n)\widetilde q_n\right)
\Bigg]\Bigg\}\cdot(\bar u-u_n^*)\geq0,
\end{align*}
a.s. for every $\bar u\in\mathbf U$ and
$n=0,\ldots,N-1$. This completes the proof.

\end{proof}

\begin{remark}
Define the Hamiltonian
\begin{align*}
H(n,\theta,\bar\xi^H,p,q)={}&b(n,x,u,\xi)p+\sigma(n,x,u,\xi)p\bar\xi^H\\
&+\beta(n,n)\sigma(n,x,u,\xi)q+l(n,x,u,\xi),
\end{align*}
where $\theta=(x,u,\xi)$. For $\theta_n=(X_n^*,u_n^*,\mathcal L(X_n^*,u_n^*))$ and $\bar\xi_n^H=\mathbb E^{\mathcal F_n}[\xi_n^H]$, the adjoint equation and variational condition become
\[
\left\{
\begin{array}{l}
p_n+q_n\eta_n+L_{n+1}
=p_{n+1}+H_x(n+1,\theta_{n+1},\bar\xi_{n+1}^H,p_{n+1},q_{n+1})\\
\qquad+\widetilde{\mathbb E}\left[
H_\mu(n+1,\widetilde\theta_{n+1},\widetilde{\bar\xi}_{n+1}^H,
\widetilde p_{n+1},\widetilde q_{n+1})(X_{n+1}^*)\right],\\[3pt]
p_N=\Phi_x(X_N^*,\mathcal L(X_N^*))\\
\qquad+\widetilde{\mathbb E}\left[
\Phi_\mu(\widetilde X_N^*,\mathcal L(X_N^*))(X_N^*)\right],\\[3pt]
q_N=0.
\end{array}
\right.
\]
and
\[
\left[
H_u(n,\theta_n,\bar\xi_n^H,p_n,q_n)
+\widetilde{\mathbb E}\left[
H_\nu(n,\widetilde\theta_n,\widetilde{\bar\xi}_n^H,
\widetilde p_n,\widetilde q_n)(u_n^*)\right]
\right]\cdot(u_n-u_n^*)\geq0.
\]
If $u_n^*$ is an interior point of $\mathbf U$, the variational inequality becomes
\[
H_u(n,\theta_n,\bar\xi_n^H,p_n,q_n)
+\widetilde{\mathbb E}\left[
H_\nu(n,\widetilde\theta_n,\widetilde{\bar\xi}_n^H,
\widetilde p_n,\widetilde q_n)(u_n^*)\right]=0,\quad a.s.
\]
for all $n=0,\ldots,N-1$. The corresponding Hamiltonian system is
\begin{equation}\label{sys}
\left\{
\begin{array}{l}
X_{n+1}^*=X_n^*+b(n,X_n^*,u_n^*,\mathcal L(X_n^*,u_n^*))\\
\qquad+\sigma(n,X_n^*,u_n^*,\mathcal L(X_n^*,u_n^*))\xi_n^H,\\[3pt]
p_n+q_n\eta_n+L_{n+1}
=p_{n+1}+H_x(n+1,\theta_{n+1},\bar\xi_{n+1}^H,p_{n+1},q_{n+1})\\
\qquad+\widetilde{\mathbb E}\left[
H_\mu(n+1,\widetilde\theta_{n+1},\widetilde{\bar\xi}_{n+1}^H,
\widetilde p_{n+1},\widetilde q_{n+1})(X_{n+1}^*)\right],\\[3pt]
p_N=\Phi_x(X_N^*,\mathcal L(X_N^*))\\
\qquad+\widetilde{\mathbb E}\left[
\Phi_\mu(\widetilde X_N^*,\mathcal L(X_N^*))(X_N^*)\right],\\[3pt]
q_N=0,\qquad X_0^*=x,\\[3pt]
H_u(n,\theta_n,\bar\xi_n^H,p_n,q_n)
+\widetilde{\mathbb E}\left[
H_\nu(n,\widetilde\theta_n,\widetilde{\bar\xi}_n^H,
\widetilde p_n,\widetilde q_n)(u_n^*)\right]=0.
\end{array}
\right.
\end{equation}
for $n=0,\ldots,N-1$.
\end{remark}

\begin{corollary}
When $H=1/2$, the fractional Gaussian noise is white noise and
\begin{equation*}
\alpha(n,k)=\beta(n,k)=
\begin{cases}
1, & \text{if } n=k,\\
0, & \text{if } n\neq k,
\end{cases}
\end{equation*}
so that $\gamma(n,k)=0$ for $k=0,1,\ldots,n-1$.

The adjoint equation then becomes
\begin{align*}
\left\{
\begin{array}{ll}
p_n+q_n\eta_n+L_{n+1}
=p_{n+1}+b_x^*(n+1)p_{n+1}
+\sigma_x^*(n+1)q_{n+1}+l_x^*(n+1)
\\[4pt]
\qquad\qquad
+\tilde{\mathbb{E}}\Big[
\tilde{b}_\mu^*(n+1)(X_{n+1}^*)\tilde{p}_{n+1}
+\tilde{\sigma}_\mu^*(n+1)(X_{n+1}^*)\tilde{q}_{n+1}
\\[4pt]
\qquad\qquad\qquad
+\tilde{l}_\mu^*(n+1)(X_{n+1}^*)
\Big],
\\[6pt]
p_N=\Phi_x(X_N^*,\mathcal{L}(X_N^*))
+\tilde{\mathbb{E}}\Big[
\Phi_\mu(\tilde{X}_N^*,\mathcal{L}(X_N^*))(X_N^*)
\Big],
\\[6pt]
q_N=0,
\end{array}
\right.
\end{align*}
For an unconstrained control set, or an interior optimal control, the variational condition becomes
\begin{align*}
&b_u^*(n)p_n+\sigma_u^*(n)q_n+l_u^*(n)
\\
&\quad+\tilde{\mathbb{E}}\Big[
\tilde{b}_\nu^*(n)(u_n^*)\tilde{p}_n
+\tilde{\sigma}_\nu^*(n)(u_n^*)\tilde{q}_n
+\tilde{l}_\nu^*(n)(u_n^*)
\Big]=0,\quad \text{a.s.},
\end{align*}
for all $n=0,1,\ldots,N-1$.

The adjoint processes $p,q$ also admit the conditional-expectation representations
\begin{align*}
p_n=\mathbb{E}\Bigg[
&p_{n+1}+b_x^*(n+1)p_{n+1}
+\sigma_x^*(n+1)q_{n+1}+l_x^*(n+1)
\\
&+\tilde{\mathbb{E}}\Big[
\tilde{b}_\mu^*(n+1)(X_{n+1}^*)\tilde{p}_{n+1}
+\tilde{\sigma}_\mu^*(n+1)(X_{n+1}^*)\tilde{q}_{n+1}
\\
&\qquad\qquad
+\tilde{l}_\mu^*(n+1)(X_{n+1}^*)
\Big]
\Bigm|\mathcal{F}_n\Bigg],
\end{align*}
and
\begin{align*}
q_n=\mathbb{E}\Bigg[
\eta_n\Bigg\{
&p_{n+1}+b_x^*(n+1)p_{n+1}
+\sigma_x^*(n+1)q_{n+1}+l_x^*(n+1)
\\
&+\tilde{\mathbb{E}}\Big[
\tilde{b}_\mu^*(n+1)(X_{n+1}^*)\tilde{p}_{n+1}
+\tilde{\sigma}_\mu^*(n+1)(X_{n+1}^*)\tilde{q}_{n+1}
\\
&\qquad\qquad
+\tilde{l}_\mu^*(n+1)(X_{n+1}^*)
\Big]
\Bigg\}\Bigm|\mathcal{F}_n\Bigg].
\end{align*}
By (H3.5), the terminal values also give
\begin{align*}
p_{N-1}
=\mathbb{E}\Bigg[
\Phi_x(X_N^*,\mathcal{L}(X_N^*))
+\tilde{\mathbb{E}}\left[
\Phi_\mu(\tilde{X}_N^*,\mathcal{L}(X_N^*))(X_N^*)
\right]
\Bigm|\mathcal{F}_{N-1}\Bigg],
\end{align*}
and
\begin{align*}
q_{N-1}
=\mathbb{E}\Bigg[
\eta_{N-1}\Bigg\{
\Phi_x(X_N^*,\mathcal{L}(X_N^*))
+\tilde{\mathbb{E}}\left[
\Phi_\mu(\tilde{X}_N^*,\mathcal{L}(X_N^*))(X_N^*)
\right]
\Bigg\}
\Bigm|\mathcal{F}_{N-1}\Bigg].
\end{align*}
Thus, in the white-noise case, the adjoint equation and optimality condition reduce to the standard discrete-time mean-field forms, see \cite{dong2022maximum}.
\end{corollary}

\section{Application to linear quadratic control}

We now consider a mean-field LQ  control problem with state equation
\begin{align}\label{4.1}
\left\{
\begin{array}{ll}
X_{n+1}
=X_n+A_nX_n+\bar{A}_n\mathbb{E}[X_n]
+B_nu_n+\bar{B}_n\mathbb{E}[u_n]
\\[3pt]\qquad
+\left[C_nX_n+\bar{C}_n\mathbb{E}[X_n]
+D_nu_n+\bar{D}_n\mathbb{E}[u_n]\right]\xi_n^H,
\\[5pt]
X_0=x,
\end{array}
\right.
\end{align}
and cost functional
\begin{align}\label{4.2}
\begin{aligned}
J(u)=\frac{1}{2}\mathbb{E}\Bigg[
&\sum_{n=0}^{N-1}\Big(
Q_nX_n^2+\bar{Q}_n(X_n-\mathbb{E}[X_n])^2
+R_nu_n^2+\bar{R}_n(u_n-\mathbb{E}[u_n])^2
\Big)
\\
&+GX_N^2+\bar{G}(X_N-\mathbb{E}[X_N])^2
\Bigg],
\end{aligned}
\end{align}
where $Q_n,\bar Q_n,G,\bar G\geq0$, $R_n>0$, and $\bar R_n\geq0$, $n\in[0,N-1]$. All state coefficients $A_n,\bar A_n,B_n,\bar B_n,C_n,\bar C_n,D_n,\bar D_n$ are deterministic. Moreover,  all coefficients are zero at $N$.

With $\bar\xi_n^H=\mathbb E[\xi_n^H\mid\mathcal F_n]$, the adjoint equation from (\ref{sys}) is
\begin{align}\label{4.3}
\left\{
\begin{array}{ll}
p_n+q_n\eta_n+L_{n+1}
=p_{n+1}
+(A_{n+1}+C_{n+1}\bar{\xi}_{n+1}^H)p_{n+1}
\\[3pt]\qquad
+\beta(n+1,n+1)C_{n+1}q_{n+1}
+(Q_{n+1}+\bar{Q}_{n+1})X_{n+1}^*
\\[3pt]\qquad
+\bar{A}_{n+1}\mathbb{E}[p_{n+1}]
+\bar{C}_{n+1}\mathbb{E}
[p_{n+1}\bar{\xi}_{n+1}^H]
\\[3pt]\qquad
+\beta(n+1,n+1)\bar{C}_{n+1}\mathbb{E}[q_{n+1}]
-\bar{Q}_{n+1}\mathbb{E}[X_{n+1}^*],
\\[6pt]
p_N=(G+\bar{G})X_N^*
-\bar{G}\mathbb{E}[X_N^*],
\\[5pt]
q_N=0.
\end{array}
\right.
\end{align}
The optimality condition is
\begin{align*}
(R_n+\bar R_n)u_n^*-\bar R_n\mathbb{E}[u_n^*]
&=-B_np_n-D_np_n\bar\xi_n^H
-\beta(n,n)D_nq_n\\
&\quad-\bar B_n\mathbb{E}[p_n]
-\bar D_n\mathbb{E}[p_n\bar\xi_n^H]
-\beta(n,n)\bar D_n\mathbb{E}[q_n].
\end{align*}
Taking expectations gives
\begin{align*}
\mathbb{E}[u_n^*]
=-\frac{1}{R_n}\Big[
(B_n+\bar B_n)\mathbb{E}[p_n]
+(D_n+\bar D_n)\mathbb{E}[p_n\bar\xi_n^H]
+\beta(n,n)(D_n+\bar D_n)\mathbb{E}[q_n]
\Big].
\end{align*}
Substituting this expression into the optimality condition gives
\begin{align}\label{LQoptimal}
u_n^*=-\frac{1}{R_n+\bar R_n}\Bigg\{
&B_np_n+D_np_n\bar\xi_n^H
+\beta(n,n)D_nq_n\notag\\
&+\bar B_n\mathbb{E}[p_n]
+\bar D_n\mathbb{E}[p_n\bar\xi_n^H]
+\beta(n,n)\bar D_n\mathbb{E}[q_n]\notag\\
&+\frac{\bar R_n}{R_n}\Big[
(B_n+\bar B_n)\mathbb{E}[p_n]\notag\\
&\qquad\qquad
+(D_n+\bar D_n)\mathbb{E}[p_n\bar\xi_n^H]\notag\\
&\qquad\qquad
+\beta(n,n)(D_n+\bar D_n)\mathbb{E}[q_n]
\Big]\Bigg\}.
\end{align}

\begin{theorem}
Let $(p,q,L)$ be the solution to BS$\Delta$E (\ref{4.3}). Then the control in (\ref{LQoptimal}) is the unique optimal control for (\ref{4.1})--(\ref{4.2}).
\end{theorem}
\begin{proof}
For any admissible control $u$, let $X$ be its corresponding
state process. Set
$\delta X_n=X_n-X_n^*$ and $\delta u_n=u_n-u_n^*$.
Then
\[
\left\{
\begin{array}{l}
\delta X_{n+1}
=(1+A_n)\delta X_n+\bar A_n\mathbb E[\delta X_n]
+B_n\delta u_n+\bar B_n\mathbb E[\delta u_n]\\
\qquad+\left[
C_n\delta X_n+\bar C_n\mathbb E[\delta X_n]
+D_n\delta u_n+\bar D_n\mathbb E[\delta u_n]
\right]\xi_n^H,\\
\delta X_0=0.
\end{array}
\right.
\]

By the discrete product identity and the adjoint equation
(\ref{4.3}), we have
\begin{align*}
&p_{n+1}\delta X_{n+1}-p_n\delta X_n\\
={}&-\delta X_{n+1}\Big[
(A_{n+1}+C_{n+1}\bar\xi_{n+1}^H)p_{n+1}
+\beta(n+1,n+1)C_{n+1}q_{n+1}\\
&\qquad\qquad
+(Q_{n+1}+\bar Q_{n+1})X_{n+1}^*
-\bar Q_{n+1}\mathbb E[X_{n+1}^*]\\
&\qquad\qquad
+\bar A_{n+1}\mathbb E[p_{n+1}]
+\bar C_{n+1}\mathbb E[p_{n+1}\bar\xi_{n+1}^H]
+\beta(n+1,n+1)\bar C_{n+1}\mathbb E[q_{n+1}]
\Big]\\
&+\delta X_{n+1}(q_n\eta_n+L_{n+1})\\
&+p_n\Big[
A_n\delta X_n+\bar A_n\mathbb E[\delta X_n]
+B_n\delta u_n+\bar B_n\mathbb E[\delta u_n]
\Big]\\
&+p_n\Big[
C_n\delta X_n+\bar C_n\mathbb E[\delta X_n]
+D_n\delta u_n+\bar D_n\mathbb E[\delta u_n]
\Big]\xi_n^H\\
={}&-\left[
A_{n+1}p_{n+1}\delta X_{n+1}
-A_np_n\delta X_n\right]\\
&-\left[
C_{n+1}p_{n+1}\delta X_{n+1}\bar\xi_{n+1}^H
-C_np_n\delta X_n\xi_n^H\right]\\
&-\left[
\beta(n+1,n+1)C_{n+1}q_{n+1}\delta X_{n+1}
-C_nq_n\delta X_n\eta_n\xi_n^H\right]\\
&-\left[
\bar A_{n+1}\mathbb E[p_{n+1}]\delta X_{n+1}
-\bar A_np_n\mathbb E[\delta X_n]\right]\\
&-\left[
\bar C_{n+1}\mathbb E[p_{n+1}\bar\xi_{n+1}^H]\delta X_{n+1}
-\bar C_np_n\mathbb E[\delta X_n]\xi_n^H\right]\\
&-\left[
\beta(n+1,n+1)\bar C_{n+1}\mathbb E[q_{n+1}]\delta X_{n+1}
-\bar C_n\mathbb E[\delta X_n]q_n\eta_n\xi_n^H\right]\\
&-\left[
(Q_{n+1}+\bar Q_{n+1})X_{n+1}^*
-\bar Q_{n+1}\mathbb E[X_{n+1}^*]
\right]\delta X_{n+1}\\
&+\Big[
(1+A_n)\delta X_n+\bar A_n\mathbb E[\delta X_n]
+B_n\delta u_n+\bar B_n\mathbb E[\delta u_n]
\Big](q_n\eta_n+L_{n+1})\\
&+\Big[
C_n\delta X_n+\bar C_n\mathbb E[\delta X_n]
+D_n\delta u_n+\bar D_n\mathbb E[\delta u_n]
\Big]\xi_n^HL_{n+1}\\
&+\Big[B_np_n\delta u_n
+\bar B_np_n\mathbb E[\delta u_n]\Big]\\
&+(p_n+q_n\eta_n)\xi_n^H
\Big[D_n\delta u_n+\bar D_n\mathbb E[\delta u_n]\Big].
\end{align*}

Taking expectations and summing over $n=0,1,\ldots,N-1$,
by the orthogonality relations in (\ref{3.8}) and
$\mathbb E[M_n\xi_n^H]
=\mathbb E[M_n\bar\xi_n^H]$ for adapted $M_n$,
the telescoping terms cancel. Using $\delta X_0=0$ and
the terminal convention, we obtain
\begin{align*}
\mathbb E[p_N\delta X_N]
={}&-\mathbb E\sum_{n=0}^{N-1}
\left[
(Q_n+\bar Q_n)X_n^*
-\bar Q_n\mathbb E[X_n^*]
\right]\delta X_n\\
&+\mathbb E\sum_{n=0}^{N-1}
\left[
B_np_n+D_np_n\bar\xi_n^H
+\beta(n,n)D_nq_n
\right]\delta u_n\\
&+\mathbb E\sum_{n=0}^{N-1}
\left[
\bar B_n\mathbb E[p_n]
+\bar D_n\mathbb E[p_n\bar\xi_n^H]
+\beta(n,n)\bar D_n\mathbb E[q_n]
\right]\delta u_n.
\end{align*}

On the other hand, by the terminal condition in (\ref{4.3}),
\[
p_N=(G+\bar G)X_N^*
-\bar G\mathbb E[X_N^*].
\]
Expanding the cost functional around $(X^*,u^*)$ and
substituting the preceding identity, we obtain
\begin{align*}
J(u)-J(u^*)
={}&\mathbb E\sum_{n=0}^{N-1}
\Bigg\{
B_np_n+D_np_n\bar\xi_n^H
+\beta(n,n)D_nq_n\\
&\qquad
+\bar B_n\mathbb E[p_n]
+\bar D_n\mathbb E[p_n\bar\xi_n^H]
+\beta(n,n)\bar D_n\mathbb E[q_n]\\
&\qquad
+R_nu_n^*
+\bar R_n\big(u_n^*-\mathbb E[u_n^*]\big)
\Bigg\}\delta u_n\\
&+\frac12\mathbb E\Bigg[
\sum_{n=0}^{N-1}\Big(
Q_n(\delta X_n)^2
+\bar Q_n(\delta X_n-\mathbb E[\delta X_n])^2\\
&\qquad\qquad\qquad
+R_n(\delta u_n)^2
+\bar R_n(\delta u_n-\mathbb E[\delta u_n])^2
\Big)\\
&\qquad\qquad
+G(\delta X_N)^2
+\bar G(\delta X_N-\mathbb E[\delta X_N])^2
\Bigg].
\end{align*}
By the optimality condition corresponding to (\ref{LQoptimal}),
\begin{align*}
&B_np_n+D_np_n\bar\xi_n^H
+\beta(n,n)D_nq_n
+\bar B_n\mathbb E[p_n]\\
&\quad+\bar D_n\mathbb E[p_n\bar\xi_n^H]
+\beta(n,n)\bar D_n\mathbb E[q_n]
+R_nu_n^*+\bar R_n(u_n^*-\mathbb E[u_n^*])=0,
\end{align*}
the linear terms in $\delta u_n$ vanish. Since
$Q_n,\bar Q_n,G,\bar G\geq0$ and
$R_n>0,\bar R_n\geq0$, all remaining terms are
nonnegative. Hence $J(u)\geq J(u^*)$, which proves
the optimality of $u^*$.

Next, we prove uniqueness. Let $u^{*,1}$ and $u^{*,2}$
be two optimal controls, with corresponding state processes
$X^1$ and $X^2$. Set
\[
\bar u_n=\frac{u_n^{*,1}+u_n^{*,2}}{2},
\qquad
\bar X_n=\frac{X_n^1+X_n^2}{2}.
\]
By the linearity of the state equation, $\{\bar X_n\}$
is the state process corresponding to $\{\bar u_n\}$.
Since the admissible control set is convex, $\bar u$ is admissible.

Let $\alpha=J(u^{*,1})=J(u^{*,2})$,  
and $\theta>0$ is a constant
such that $R_n\geq\theta$ for all $n=0,\ldots,N-1$.

Using the identity
\[
a^2+b^2
=2\left(\frac{a+b}{2}\right)^2
+2\left(\frac{a-b}{2}\right)^2,
\]
we obtain
\begin{align*}
2\alpha
={}&J(u^{*,1})+J(u^{*,2})\\
={}&2J(\bar u)
+\frac14\mathbb E\Bigg[
\sum_{n=0}^{N-1}\Big\{
Q_n(X_n^1-X_n^2)^2\\
&\qquad
+\bar Q_n\Big(
X_n^1-X_n^2-\mathbb E[X_n^1-X_n^2]
\Big)^2\\
&\qquad
+R_n(u_n^{*,1}-u_n^{*,2})^2\\
&\qquad
+\bar R_n\Big(
u_n^{*,1}-u_n^{*,2}
-\mathbb E[u_n^{*,1}-u_n^{*,2}]
\Big)^2
\Big\}\\
&\qquad
+G(X_N^1-X_N^2)^2\\
&\qquad
+\bar G\Big(
X_N^1-X_N^2-\mathbb E[X_N^1-X_N^2]
\Big)^2
\Bigg]\\
\geq{}&2\alpha
+\frac{\theta}{4}\mathbb E\sum_{n=0}^{N-1}
|u_n^{*,1}-u_n^{*,2}|^2.
\end{align*}
Therefore,
\[
\mathbb E\sum_{n=0}^{N-1}
|u_n^{*,1}-u_n^{*,2}|^2=0,
\]
which proves the uniqueness of the optimal control.
\end{proof}

\section{An Application to Regional Air Pollution Control}

We now consider a regional pollution-control model in which atmospheric mixing couples the pollution loads and abatement decisions of enterprises. Persistent environmental disturbances are represented by fractional Gaussian noise with $H\in(1/2,1)$.

Let $X_n$ and $u_n$ denote the pollution load and abatement intensity of a representative enterprise. Its state equation is
\begin{equation*}
\left\{
\begin{aligned}
X_{n+1}={}&(1-\delta_n)X_n+e_n
+\alpha_n\big(\mathbb E[X_n]-X_n\big)\\
&-\beta_nu_n-\bar\beta_n\mathbb E[u_n]
+\big(\sigma_{0,n}+\sigma_{1,n}u_n
+\sigma_{2,n}\mathbb E[u_n]\big)\xi_n^H,\\
X_0={}&x.
\end{aligned}
\right.
\qquad n=0,1,\ldots,N-1.
\end{equation*}
 Here, $e_n$ is the baseline emission rate, $\delta_n>0$ the natural dissipation rate, and $\alpha_n\geq0$ the atmospheric mixing coefficient. The coefficients $\beta_n>0$ and $\bar\beta_n\geq0$ measure individual and regional abatement effects, while $\sigma_{0,n},\sigma_{1,n},\sigma_{2,n}$ describe background and abatement-dependent fluctuations.

The cost functional balances abatement expenditure against environmental damage:
\begin{align*}
J(u)=\mathbb E\bigg[
&\sum_{n=0}^{N-1}
\bigg(
\frac{R_n}{2}u_n^2
+\frac{\bar R_n}{2}
\big(\mathbb E[u_n]\big)^2
+Q_nX_n
\bigg)
+GX_N
\bigg],
\end{align*}
Here, $R_n>0$, $\bar R_n\geq0$, $Q_n\geq0$, and $G>0$. The quadratic terms penalize individual and regional abatement, $Q_n$ and $G$ weight running and terminal pollution costs.

The associated adjoint equation is
\begin{equation*}
\begin{cases}
\begin{aligned}
p_n+q_n\eta_n+L_{n+1}
={}&(1-\delta_{n+1}-\alpha_{n+1})p_{n+1}+Q_{n+1}+\alpha_{n+1}\mathbb E[p_{n+1}],
\end{aligned}\\[2mm]
p_N=G,\qquad q_N=0.
\end{cases}
\end{equation*}
Here, $\delta_N=\alpha_N=Q_N=0$ by (H3.5).

For the unconstrained control set $\mathbf U=\mathbb R$, stationarity gives
\begin{equation}\label{eq:pollution-necessary}
\begin{aligned}
&
-\beta_np_n
+\sigma_{1,n}p_n
\sum_{k=0}^{n-1}\gamma(n,k)\xi_k^H
+\beta(n,n)\sigma_{1,n}q_n
+R_nu_n^*\\
&+\tilde{\mathbb E}\bigg[
-\bar{\beta}_n\tilde p_n
+\bar R_n\mathbb E[u_n^*]
+\sigma_{2,n}\tilde p_n
\sum_{k=0}^{n-1}\gamma(n,k)\tilde\xi_k^H
+\beta(n,n)\sigma_{2,n}\tilde q_n
\bigg]=0,
\end{aligned}
\end{equation}
almost surely for $n=0,1,\ldots,N-1$.

According to the existence and uniqueness of the solution of BS$\Delta$Es, $q_n=L_{n+1}=0$. Moreover,
\begin{equation*}
p_n=
G\prod_{j=n+1}^{N-1}(1-\delta_j)
+\sum_{k=n+1}^{N-1}
Q_k\prod_{j=n+1}^{k-1}(1-\delta_j),
\quad n\in[0,N-1].
\end{equation*}
Substituting into (\ref{eq:pollution-necessary}) gives
\begin{equation*}
\begin{aligned}
\bigg[
&R_nu_n^*+\bar R_n\mathbb E[u_n^*]
-(\beta_n+\bar\beta_n)p_n
+\sigma_{1,n}p_n
\sum_{k=0}^{n-1}\gamma(n,k)\xi_k^H
\bigg]=0.
\end{aligned}
\end{equation*}
Taking expectations and substituting the resulting mean control gives
\begin{equation*}
\begin{aligned}
\mathbb{E}[u_n^*]
&=\frac{(\beta_n+\bar{\beta}_n)p_n}
{R_n+\bar R_n},\\
u_n^*
&=\frac{(\beta_n+\bar{\beta}_n)p_n}
{R_n+\bar R_n}
-\frac{\sigma_{1,n}p_n}{R_n}
\sum_{k=0}^{n-1}\gamma(n,k)\xi_k^H,
\end{aligned}
\end{equation*}
respectively.

Substituting the optimal control into the state equation and taking expectations gives
\begin{align*}
\mathbb E[X_{n+1}]
={}(1-\delta_n)\mathbb E[X_n]+e_n
-\frac{(\beta_n+\bar\beta_n)^2}{R_n+\bar R_n}p_n
-\frac{\sigma_{1,n}^2p_n}{R_n}
\mathbb E\left[
\left(\mathbb E[\xi_n^H\mid\mathcal F_n]\right)^2
\right],
\end{align*}
for $n\in[0,N-1]$. By the innovation representation in Section 2,
\begin{align*}
\mathbb E\left[
\left(\mathbb E[\xi_n^H\mid\mathcal F_n]\right)^2
\right]
=\mathbb E\left[
\left(\sum_{k=0}^{n-1}\beta(n,k)\eta_k\right)^2
\right]=\sum_{k=0}^{n-1}\beta^2(n,k).
\end{align*}
Hence, the expected state satisfies the deterministic difference equation
\begin{align*}
\mathbb E[X_{n+1}]
={}&(1-\delta_n)\mathbb E[X_n]+e_n
-\frac{(\beta_n+\bar\beta_n)^2}{R_n+\bar R_n}p_n-\frac{\sigma_{1,n}^2p_n}{R_n}
\sum_{k=0}^{n-1}\beta^2(n,k).
\end{align*}

For time-independent coefficients, the adjoint process is
\begin{equation*}
p_n
=G(1-\delta)^{N-1-n}
+\frac{Q}{\delta}
\left[1-(1-\delta)^{N-1-n}\right],
\quad n=0,1,\ldots,N-1.
\end{equation*}
The corresponding optimal control is
\begin{equation*}
\begin{aligned}
u_n^*
={}\left\{
G(1-\delta)^{N-1-n}
+\frac{Q}{\delta}
\left[1-(1-\delta)^{N-1-n}\right]
\right\}\times\left[
\frac{\beta+\bar{\beta}}{R+\bar R}
-\frac{\sigma_1}{R}
\sum_{k=0}^{n-1}\gamma(n,k)\xi_k^H
\right],
\end{aligned}
\end{equation*}
for $n\in[0,N-1]$.

For a numerical illustration, choose the following parameters for $n=0,\ldots,N-1$:
\[
\begin{gathered}
N=10,\quad M=15,\quad H=0.75,\quad X_0=5,\\
e=0.7,\quad \delta=0.08,\quad \alpha=0.12,\\
\beta=0.4,\quad \bar{\beta}=0.2,\\
\sigma_0=0.03,\quad \sigma_1=0.02,\quad
\sigma_2=0.01,\\
R=1.5,\quad \bar R=0.5,\quad Q=0.2,\quad G=2.
\end{gathered}
\]
We simulate $M=15$ representative enterprises driven by independent fractional Gaussian noise sequences with the same Hurst parameter. 

\begin{figure}[htbp]
\centering
\includegraphics[width=0.8\textwidth]{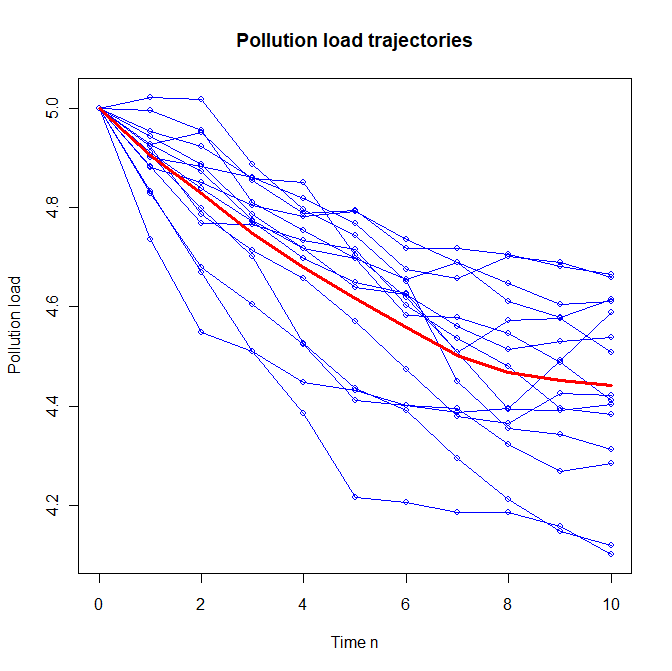}
\caption{Pollution load trajectories of individual enterprises and their theoretical mean.}

\end{figure}

\begin{figure}[htbp]
\centering
\includegraphics[width=0.8\textwidth]{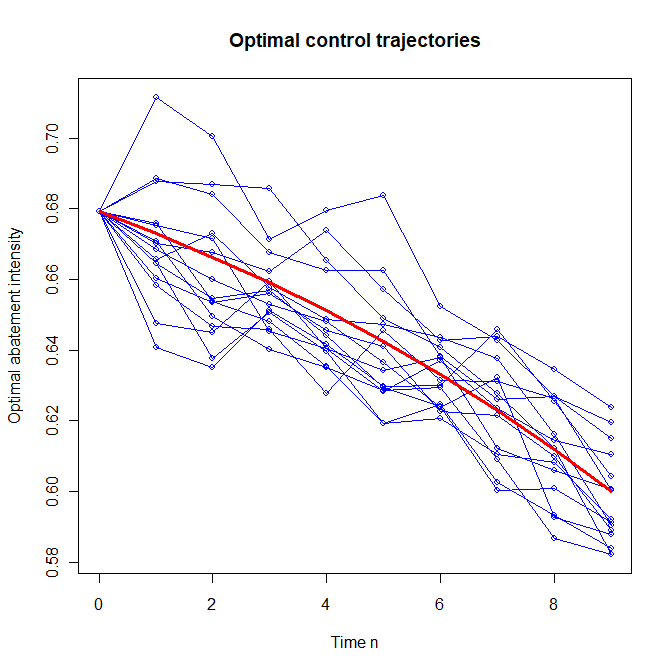}
\caption{Optimal abatement control trajectories of individual enterprises and their theoretical mean.}

\end{figure}

\section{Acknowledgments}

This work was supported by the National Key R$\&$D Program of China (Grant No. 2023YFA1009200) and the National Natural Science Foundation of China (Grant No. 12471417).

\FloatBarrier
\bibliography{main}
\end{document}